\documentclass[11pt]{article}
\usepackage[margin=1in]{geometry}
\usepackage{amsmath, amssymb, amsthm}
\usepackage{microtype}
\usepackage{enumitem}
\usepackage{hyperref}

\newtheorem{theorem}{Theorem}
\newtheorem{lemma}[theorem]{Lemma}
\newtheorem{corollary}[theorem]{Corollary}
\newtheorem{proposition}[theorem]{Proposition}

\newcommand{\cS}{\mathcal{S}}
\newcommand{\cF}{\mathcal{F}}
\newcommand{\cT}{\mathcal{T}}
\newcommand{\cU}{\mathcal{U}}

\title{A Near-Quadratic Upper Bound for 2-Weakly Compatible Split Systems}
\author{Pei Wu}
\date{\today}

\begin{document}
	\maketitle
	
	\begin{abstract}
		We study the Tur\'an-type extremal problem of determining the maximum cardinality $M(n)$ of a 2-weakly compatible split system on an $n$-element ground set. Previously, $M(n)$ was bounded above by $3\binom{n}{4}+\binom{n}{2}$ and later by $O(n^{5/2})$, whereas circular split systems provide a lower bound of $\binom{n}{2}$. We prove that there exists an absolute constant $B>0$ such that
		\[
		M(n)\le n^2\exp\!\bigl(B(\log\log n)^2\bigr)
		\]
		for all sufficiently large $n$. The proof relies on a ball-covering argument that reduces bounding $M(n)$ to estimating ball sizes and applying a quadratic bound for a stronger one-anchor forbidden configuration, yielding a sub-polynomial recursion on the normalized extremal function $M(n)/n^2$.
	\end{abstract}
	
	\section{Introduction}
	
	In extremal graph theory, Tur\'an's theorem~\cite{Turan1941} determines the maximum number of edges in an $n$-vertex graph avoiding a complete subgraph $K_r$ ($r>2$). More generally, for a fixed forbidden graph $H$, the Tur\'an number $\operatorname{ex}(n,H)$ is the maximum number of edges in an $n$-vertex $H$-free graph. This framework extends naturally to set systems: given a forbidden configuration (or family of configurations) $F$, one asks for the maximum size $\operatorname{forb}(m,F)$ of a set system on an $m$-element ground set that avoids $F$; see~\cite{AnsteeSali2013} for a survey. By the Sauer--Shelah lemma~\cite{Sauer1972,Shelah1972,VapnikChervonenkis1971}, $\operatorname{forb}(m,F)$ grows at most polynomially in $m$ for every nonempty $F$.
	
	In this paper, we study the analogous extremal problem for \emph{split systems}. A split is an unordered bipartition of a finite ground set $X$. This problem arises in phylogenetics~\cite{YangGrunewaldWan2013}. A split system is \emph{compatible} if it avoids the configuration $\{12\mid 34,\;13\mid 24\}$~\cite{Buneman1971}. On an $n$-element ground set with $n\ge 2$, the maximum number of nonempty compatible splits is $2n-3$.
	
	A split system is \emph{weakly compatible} if it avoids $\{12\mid 34,\;13\mid 24,\;14\mid 23\}$~\cite{BandeltDress1992}. On an $n$-element ground set with $n\ge 2$, the maximum number of nonempty weakly compatible splits is $\binom{n}{2}$, attained by circular split systems.
	
	We consider the larger class of \emph{2-weakly compatible} split systems, defined by the forbidden configuration
	\[
	\{123\mid 456,\; 124\mid 356,\; 125\mid 346,\; 126\mid 345\}.
	\]
	A linear-algebra argument in~\cite{YangGrunewaldWan2013} showed that any 2-weakly compatible split system on an $n$-element ground set has size at most $3\binom{n}{4}+\binom{n}{2}$, and an earlier graph-theoretic discharging argument by Wu and Gr\"unewald improved this upper bound to $O(n^{5/2})$. On the other hand, circular split systems remain 2-weakly compatible and give a lower bound of $\binom{n}{2}$.
	
	Our main result closes the exponent gap and provides an explicit sub-polynomial bound on the factor multiplying $n^2$.
	
	\begin{theorem}\label{thm:main}
		Let $M(n)$ be the maximum size of a 2-weakly compatible split system on an $n$-element ground set. There exists an absolute constant $B>0$ such that, for all sufficiently large $n$,
		\[
		M(n)\le n^2\exp\!\bigl(B(\log\log n)^2\bigr).
		\]
		In particular, $M(n)=O_\varepsilon(n^{2+\varepsilon})$ for every $\varepsilon>0$, and together with the $\binom{n}{2}$ lower bound from circular split systems, this gives $M(n)=n^{2+o(1)}$.
	\end{theorem}
	
	\subsection*{Overview of the proof}
	
	To control $M(n)$ recursively, we introduce the normalized maximum
	\[
	H(x) := \max_{1\le t\le x}\frac{M(t)}{t^2} \qquad (x\ge 1),
	\]
	where the maximum is taken over integers $t$. Given an extremal 2-weakly compatible split system $\cS$ on an $n$-element ground set, we choose a separation scale $r=\rho n$ with $\rho\sim n^{-1/20}$ and establish the recursion
	\[
	H(x)\le D(\log x)^2 H(x^{19/20})
	\]
	for an absolute constant $D\ge 1$ and all sufficiently large $x$. The proof requires two ingredients:
	
	\begin{enumerate}
		\item\emph{Ball estimation.} Let $B_\cS(s,r)$ denote the set of splits in $\cS$ at distance at most $r$ from a split $s$. Heuristically, the splits in $B_\cS(s,r)$ differ from $s$ in at most $3r$ elements on one side. This leads to estimates in two cases: the ball $B_\cS(\varnothing\mid X,r)$ around the empty split has size at most $O\bigl(n^2 r^{-2}\log r\, M(3r)\bigr)$ (more precisely, a weighted sum over scales up to $3r$), while for a sufficiently balanced split $s$, the ball $B_\cS(s,r)$ has size at most $2M(6r)$.
		\item\emph{A packing bound for 2-weakly compatible split systems.} If $\mathcal P$ is a 2-weakly compatible split system in which every pair of splits is at distance at least $\rho n$, and $\rho$ is not too small, say $\rho^{20}\ge n^{-1}$, then $|\mathcal P|=O(\rho^{-2}(\log n)^2)$.
	\end{enumerate}
	
	Given these, let $\rho\sim n^{-1/20}$ and $r=\rho n$. Choose an inclusion-maximal $\mathcal P\subseteq \cS$ among the balanced splits whose elements are pairwise at distance at least $\rho n$. By maximality, the balanced splits of $\cS$ are covered by the balls $B_\cS(s,r)$, $s\in\mathcal P$. Hence
	\[
	M(n)\lesssim n^2 r^{-2}\log r\, M(3r)+2\rho^{-2}(\log n)^2 M(6r).
	\]
	Since $r=\rho n$, the second term dominates, which yields the recursion above.
	
	\section{Preliminaries and the $F_1$ input}\label{sec:prelim}
	
	Let $X$ be a finite ground set of size $n$. A \emph{split} of $X$ is an unordered bipartition $\{A,B\}$ of $X$, written $A\mid B$ (so $A\mid B$ and $B\mid A$ denote the same split). When writing explicit splits on small sets, we omit braces and commas, e.g., $123\mid 456$ denotes $\{1,2,3\}\mid\{4,5,6\}$. The \emph{size} of a split $A\mid B$ is $\min(|A|,|B|)$. A split of size $0$ is called \emph{empty}, and a split of size $1$ is called \emph{trivial}. For convenience, we allow split systems to contain the empty split $\varnothing\mid X$. A \emph{split system} on $X$ is a collection $\cS$ of splits of $X$.
	
	For a subset $X'\subseteq X$, the \emph{restriction} of a split system $\cS$ to $X'$ is
	\[
	\cS|_{X'} := \{(A\cap X')\mid (B\cap X') : A\mid B\in\cS\}.
	\]
	Two split systems are \emph{isomorphic} if one can be obtained from the other by a bijection between their ground sets. Given a split system $\cF$ on a $k$-element set, we say that a split system $\cS$ on $X$ \emph{avoids} $\cF$ (or is \emph{$\cF$-free}) if no restriction $\cS|_{X'}$ to a $k$-element subset $X'\subseteq X$ contains a subsystem isomorphic to $\cF$. In this case, $\cF$ is called a \emph{forbidden configuration}.
	
	We consider two forbidden configurations, on $\{1,\ldots,5\}$ and $\{1,\ldots,6\}$, respectively:
	\begin{align*}
		F_1 &= \{12\mid 345,\; 13\mid 245,\; 14\mid 235,\; 15\mid 234\},\\
		F_2 &= \{123\mid 456,\; 124\mid 356,\; 125\mid 346,\; 126\mid 345\}.
	\end{align*}
	In $F_1$, the \emph{anchor} is $1$ and the \emph{private elements} are $2,3,4,5$. In $F_2$, the anchors are $1,2$ and the private elements are $3,4,5,6$. Each anchor lies on the left side of every displayed split, and each private element lies on the left side of exactly one. A witness in $X$ is obtained by relabelling the numbered configuration with distinct elements of $X$. By definition, the $F_2$-free split systems are precisely the 2-weakly compatible split systems.
	
	Our proof uses the following quadratic upper bound for $F_1$-free split systems as a black-box input.
	
	\begin{theorem}[Pei Wu, thesis, Theorem~29; see Appendix~\ref{app:F1}]\label{thm:F_1-bound}
		Let $M_1(n)$ be the maximum size of an $F_1$-free split system on an $n$-element ground set. There exists an absolute constant $C>0$ such that
		\[
		M_1(n) < C(n+1)^2
		\]
		for all $n\ge 1$.
	\end{theorem}
	
	This theorem appeared in~\cite{Wu2016thesis}; a self-contained proof is presented in Appendix~\ref{app:F1}.
	
	Finally, we measure how far apart two splits are by their Hamming distance modulo complementation. Writing $A^c := X\setminus A$ and denoting symmetric difference by $\triangle$, we define the \emph{split distance} between $A\mid A^c$ and $B\mid B^c$ by
	\[
	d(A\mid A^c,\; B\mid B^c) := \min\bigl(|A\triangle B|,\; |A\triangle B^c|\bigr).
	\]
	Equivalently, $d(A\mid A^c,\; B\mid B^c)$ is the minimum number of elements on which a choice of orientations for the two splits disagree. Note that $d$ takes integer values, and that the sets $A\triangle B$ (where $A$ and $B$ disagree) and $A\triangle B^c = (A\triangle B)^c$ (where $A$ and $B$ agree) both have size at least $d(A\mid A^c,\; B\mid B^c)$. For a split system $\cS$, a split $s$, and an integer $r\ge 0$, the \emph{ball} of radius $r$ around $s$ is
	\[
	B_\cS(s,r):=\{s'\in\cS : d(s,s')\le r\}.
	\]
	Note that $d(\varnothing\mid X,\,A\mid A^c)=\operatorname{size}(A\mid A^c)$, so $B_\cS(\varnothing\mid X,r)$ is the set of splits in $\cS$ of size at most $r$.

	\section{Ball-size estimates}\label{sec:balls}
	
	We now establish two localization properties of $F_2$-free split systems: Corollary~\ref{cor:small-ball} bounds the ball around the empty split $\varnothing\mid X$, and Corollary~\ref{cor:ball-size} bounds balls around balanced splits. Throughout, $M(\cdot)$ is as in Theorem~\ref{thm:main}, and we use that restrictions of an $F_2$-free split system are $F_2$-free.
	
	\begin{lemma}[Small sides]\label{lem:small}
		Let $\cS$ be an $F_2$-free split system on $X$. For each split in $\cS$, choose a side of minimum size (breaking ties arbitrarily if both sides have size $n/2$). Fix two distinct elements $p,q\in X$ and an integer $r\ge 1$. Then the union of all chosen smaller sides of size at most $r$ that contain both $p$ and $q$ has size at most $3r$.
	\end{lemma}
	
	\begin{proof}
		Let $\mathcal{A}$ be the family of all chosen smaller sides of size at most $r$ containing both $p$ and $q$, and let $U:=\bigcup_{A\in\mathcal{A}} A$. Choose an inclusion-minimal subfamily $\mathcal{B}\subseteq\mathcal{A}$ such that $\bigcup_{A\in\mathcal{B}} A = U$. By minimality, each $A\in\mathcal{B}$ contains a private element $u_A\in A\setminus \bigcup_{A'\in\mathcal{B}\setminus\{A\}} A'$.
		
		If $|\mathcal{B}|\ge 4$, pick four distinct sets $A_1,A_2,A_3,A_4\in\mathcal{B}$ with private elements $u_1,u_2,u_3,u_4$. Because $p$ and $q$ lie in every set in $\mathcal{B}$, they are distinct from $u_1,u_2,u_3,u_4$. Thus, on the $6$-element set $\{p,q,u_1,u_2,u_3,u_4\}$, the four splits corresponding to $A_1,A_2,A_3,A_4$ form an $F_2$ witness with anchors $p,q$, contradicting that $\cS$ is $F_2$-free. Hence $|\mathcal{B}|\le 3$, and therefore
		\[
		|U| = \left|\bigcup_{A\in\mathcal{B}} A\right| \le \sum_{A\in\mathcal{B}} |A| \le 3r. \qedhere
		\]
	\end{proof}
	
	\begin{corollary}[Ball around the empty split]\label{cor:small-ball}
		Let $\cS$ be an $F_2$-free split system on an $n$-element ground set $X$, and let $r\ge 2$ be an integer with $3r\le n$. Then
		\begin{equation}\label{eq:small-ball}
			|B_\cS(\varnothing\mid X,r)| \le 1 + n + n^2\!\left(\frac{M(3r)}{\binom{r}{2}} + \sum_{u=2}^{r-1}\frac{4M(3u)}{(u-1)u(u+1)}\right).
		\end{equation}
	\end{corollary}
	
	\begin{proof}
		For each integer $j\ge 0$, let $S_j$ be the number of splits in $\cS$ of size $j$. Since $S_0\le 1$ and $S_1\le n$, we have $|B_\cS(\varnothing\mid X,r)| \le 1 + n + \sum_{j=2}^r S_j$.
		
		Fix an integer $u$ with $2\le u\le r$ and an unordered pair of distinct elements $\{p,q\}\subseteq X$. Let $U$ be the union of all chosen smaller sides of size at most $u$ containing $\{p,q\}$. By Lemma~\ref{lem:small}, $|U|\le 3u\le 3r\le n$, so we may choose a subset $U'\subseteq X$ with $U\subseteq U'$ and $|U'|=3u$. Restricting each such split $A\mid A^c$ to $U'$ yields the unordered split $A\mid (U'\setminus A)$ of $U'$. Since $A\subseteq U'$, the ordered pair $(A, U'\setminus A)$ determines $A$ uniquely, and forgetting orientation yields fibers of size at most $2$. Because $\cS|_{U'}$ is $F_2$-free on $3u$ elements, there are at most $2|\cS|_{U'}|\le 2M(3u)$ chosen smaller sides of size at most $u$ containing $\{p,q\}$.
		
		Double-counting incidences between unordered pairs $\{p,q\}\in\binom{X}{2}$ and splits of size $j\in\{2,\ldots,u\}$ yields
		\[
		A_u := \sum_{j=2}^u \binom{j}{2} S_j \le \binom{n}{2}\cdot 2M(3u) = n(n-1)M(3u) \le n^2 M(3u).
		\]
		Setting $A_1:=0$, we have $S_j = (A_j - A_{j-1})/\binom{j}{2}$ for every $j\ge 2$. Summing by parts gives
		\[
		\sum_{j=2}^r S_j
		= \sum_{j=2}^r \frac{A_j - A_{j-1}}{\binom{j}{2}}
		= \frac{A_r}{\binom{r}{2}} + \sum_{u=2}^{r-1} A_u \left(\frac{1}{\binom{u}{2}} - \frac{1}{\binom{u+1}{2}}\right).
		\]
		Since
		\[
		\frac{1}{\binom{u}{2}} - \frac{1}{\binom{u+1}{2}}
		= \frac{4}{(u-1)u(u+1)} > 0,
		\]
		substituting $A_u\le n^2 M(3u)$ for $2\le u\le r$ establishes~\eqref{eq:small-ball}.
	\end{proof}
	
	Next, we localize all splits within a small split-distance ball around a balanced split.
	
	\begin{lemma}[Balls around balanced splits]\label{lem:balls}
		Let $\cS$ be an $F_2$-free split system on $X$, and let $r\ge 1$ be an integer. Suppose $s = B\mid B^c$ is a split of $X$ with $\operatorname{size}(s)\ge 4r+2$. Then all splits in $B_\cS(s,r)$ can be oriented so that their chosen sides agree with $B$ outside a common set $W\subseteq X$ of size at most $6r$.
	\end{lemma}
	
	\begin{proof}
		For each split in $B_\cS(s,r)$, orient it as $A\mid A^c$ so that $|A\triangle B|\le r$. Let $\mathcal{A}$ be the resulting collection of oriented sides $A$. We decompose $A\triangle B$ into the additions $A\setminus B$ and the deletions $B\setminus A$.
		
		First consider $W_+ := \bigcup_{A\in\mathcal{A}} (A\setminus B)$, and choose an inclusion-minimal subfamily $\mathcal{A}'\subseteq\mathcal{A}$ with $\bigcup_{A\in\mathcal{A}'} (A\setminus B) = W_+$. Each $A\in\mathcal{A}'$ has a private element $u_A\in (A\setminus B)\setminus \bigcup_{A'\in\mathcal{A}'\setminus\{A\}}(A'\setminus B)$. If $|\mathcal{A}'|\ge 4$, pick four distinct sets $A_1,A_2,A_3,A_4\in\mathcal{A}'$ with private elements $u_1,u_2,u_3,u_4\in B^c$. For each $i\in\{1,2,3,4\}$, we have $|B\setminus A_i|\le |A_i\triangle B|\le r$, so
		\[
		\left|B\cap \bigcap_{i=1}^4 A_i\right|
		\ge |B| - \sum_{i=1}^4 |B\setminus A_i|
		\ge (4r+2) - 4r = 2.
		\]
		Choosing two distinct elements $p,q\in B\cap\bigcap_{i=1}^4 A_i$, the four splits $A_i\mid A_i^c$ restricted to $\{p,q,u_1,u_2,u_3,u_4\}$ witness $F_2$, a contradiction. Therefore $|\mathcal{A}'|\le 3$, and since $|A\setminus B|\le r$ for every $A\in\mathcal{A}'$, we obtain $|W_+|\le 3r$.
		
		Applying the same argument to the complementary oriented sides $A^c$ centered at $B^c$ (using $|A^c\triangle B^c|=|A\triangle B|\le r$ and $|B^c|\ge 4r+2$) bounds the union of all deletions $W_- := \bigcup_{A\in\mathcal{A}}(B\setminus A) = \bigcup_{A\in\mathcal{A}}(A^c\setminus B^c)$ by $|W_-|\le 3r$. Setting $W:=W_+\cup W_-$ gives $|W|\le 6r$, and $A\triangle B\subseteq W$ for every $A\in\mathcal{A}$, meaning every $A\in\mathcal{A}$ agrees with $B$ on $X\setminus W$.
	\end{proof}
	
	\begin{corollary}[Size of balanced balls]\label{cor:ball-size}
		Under the assumptions of Lemma~\ref{lem:balls}, if $6r\le n$, then
		\[
		|B_\cS(s,r)| \le 2M(6r).
		\]
	\end{corollary}
	
	\begin{proof}
		Let $W\subseteq X$ be the set of size at most $6r$ given by Lemma~\ref{lem:balls}, and choose any subset $W'\subseteq X$ with $W\subseteq W'$ and $|W'|=6r$. Because $A\triangle B\subseteq W\subseteq W'$, every oriented side $A$ in $B_\cS(s,r)$ satisfies $A\setminus W' = B\setminus W'$, so restriction to $W'$ is injective on the oriented sides $A$. Passing to unordered splits of $W'$ identifies at most two oriented sides (complements inside $W'$), whence $|B_\cS(s,r)|\le 2|\cS|_{W'}|\le 2M(6r)$.
	\end{proof}
	
	\section{A packing bound for separated splits}\label{sec:separated}
	
	In this section, we show that a family of $K$ pairwise well-separated splits in an $F_2$-free system cannot be much larger than $\rho^{-2}(\log(2K))^2$, provided the ground set is sufficiently large relative to $K$ and $\rho^{-1}$.
	
	\begin{lemma}[Separated splits]\label{lem:separated}
		Let $K\ge 2$ distinct splits of an $F_2$-free split system on an $n$-element ground set have pairwise distance at least $\rho n$, where $0<\rho<1$. If
		\[
		16\binom{K}{4}\le \frac{\rho n}{2},
		\]
		then
		\[
		K \le C\bigl(2 + 8\rho^{-1}\log(2K)\bigr)^2,
		\]
		where $C$ is the constant from Theorem~\ref{thm:F_1-bound}.
	\end{lemma}
	
	\begin{proof}
		Let $\cS_0$ be the collection of $K$ separated splits on the ground set $X$ ($|X|=n$), and fix an arbitrary orientation for each split in $\cS_0$.
		
		\paragraph{Step 1: Deleting singleton cells.}
		For every $4$-element subset of $\cS_0$, classify the elements of $X$ into $2^4=16$ cells according to their $4$-bit membership vectors with respect to the chosen orientations of the four splits. Whenever a cell has size exactly $1$, mark its unique element. Let $D\subseteq X$ be the union of all marked elements over all $\binom{K}{4}$ four-tuples of splits in $\cS_0$. Since each four-tuple contributes at most $16$ marked elements, we have
		\[
		|D| \le 16\binom{K}{4} \le \frac{\rho n}{2}.
		\]
		
		\paragraph{Step 2: $F_1$-freeness on $X\setminus D$.}
		We claim that the restriction $\cS_0|_{X\setminus D}$ is $F_1$-free. Suppose to the contrary that four splits in $\cS_0$ induce an $F_1$ witness on a $5$-element subset $\{x,a,b,c,d\}\subseteq X\setminus D$, with anchor $x$ and private elements $a,b,c,d$. Re-orient each of these four original splits on $X$ so that its chosen side contains $x$ (and one of $a,b,c,d$, while excluding the other three). Changing orientations independently simply permutes the $16$ cells of the partition of $X$ induced by these four splits, so the collection of singleton cells is unchanged.
		
		Consider the common cell of these four re-oriented splits---that is, the set of all elements in $X$ lying on the same side as $x$ in all four splits. Clearly $x$ belongs to this cell. If this cell contained no other element in $X$, then it had size $1$ before deletion, so $x$ would have been marked and placed in $D$, contradicting $x\in X\setminus D$. Therefore, the common cell must contain at least one other element $y\in X\setminus\{x\}$. (Because this argument inspects cell sizes \emph{before} deletion, it remains valid even if $y$ itself belongs to $D$.) Since $y$ lies on the $x$-side of all four splits, $y\notin\{a,b,c,d\}$. Hence the four original splits restricted to $\{x,y,a,b,c,d\}$ form an $F_2$ witness in $\cS_0$, a contradiction.
		
		\paragraph{Step 3: Random sampling.}
		Set $X':=X\setminus D$. For any two distinct splits $A\mid A^c$ and $B\mid B^c$ in $\cS_0$, both their disagreement set $A\triangle B$ and their agreement set $A\triangle B^c$ have size at least $\rho n$ in $X$. After deleting $D$, each of $(A\triangle B)\cap X'$ and $(A\triangle B^c)\cap X'$ still has size at least $\rho n - \rho n/2 = \rho n/2$. Since $|X'|\le n$, each of these two sets occupies at least a $\rho/2$ fraction of $X'$.
		
		Set $m := \lceil 8\rho^{-1}\log(2K)\rceil$, and sample $m$ elements independently and uniformly with replacement from $X'$. Let $S\subseteq X'$ be the random set of distinct elements obtained, so $|S|\le m$. Two splits $A\mid A^c$ and $B\mid B^c$ in $\cS_0$ induce the same unordered split on $S$ if and only if $S$ misses either $(A\triangle B)\cap X'$ or $(A\triangle B^c)\cap X'$. The probability of this collision for a fixed pair of splits is therefore at most
		\[
		2\left(1-\frac{\rho}{2}\right)^m
		\le 2\exp\left(-\frac{\rho m}{2}\right)
		\le 2\exp\bigl(-4\log(2K)\bigr)
		= \frac{2}{(2K)^4}
		= \frac{1}{8K^4}.
		\]
		By the union bound over all $\binom{K}{2} < K^2/2$ pairs of splits in $\cS_0$, the probability that any two splits collide on $S$ is strictly less than
		\[
		\frac{K^2}{2}\cdot \frac{1}{8K^4} = \frac{1}{16K^2} < 1.
		\]
		Hence there exists a realization of $S$ that distinguishes all $K$ splits in $\cS_0$.
		
		Restricting $\cS_0$ to $S$ yields $K$ distinct splits in an $F_1$-free split system on the ground set $S$, where $|S|\le m$. Applying Theorem~\ref{thm:F_1-bound} and using $m < 1 + 8\rho^{-1}\log(2K)$, we obtain
		\[
		K \le M_1(|S|) < C(|S|+1)^2 \le C(m+1)^2 \le C\bigl(2 + 8\rho^{-1}\log(2K)\bigr)^2. \qedhere
		\]
	\end{proof}
	
	\section{Proof of Theorem~\ref{thm:main}}\label{sec:proof}
	
	\begin{proof}[Proof of Theorem~\ref{thm:main}]
		For real $x\ge 1$, define
		\[
		H(x) := \max_{1\le t\le x}\frac{M(t)}{t^2},
		\]
		where the maximum is taken over integers $t$. Since $M(1)=1$, we have $H(x)\ge 1$ for all $x\ge 1$, and $H$ is nondecreasing. We will first show that there exist an absolute constant $D\ge 1$ and a threshold $x_0\ge 2$ such that for all real $x\ge x_0$,
		\begin{equation}\label{eq:quant-recursion}
			H(x)\le D(\log x)^2 H(x^{19/20}).
		\end{equation}
		
		Fix a sufficiently large integer $n$ and an $F_2$-free split system $\cS$ on an $n$-element ground set. Set $r:=\lfloor n^{19/20}/13\rfloor$ and $\rho:=r/n$, so that $\rho n=r$ and $\rho=\Theta(n^{-1/20})$. We partition $\cS$ into small splits (size at most $4r+2$) and balanced splits (size strictly greater than $4r+2$). For all sufficiently large $n$ we have $12r+6\le n^{19/20}$ and $6r\le n^{19/20}\le n$, which we use freely below.
		
		\paragraph{Step 1: Counting the small splits.}
		The small splits are exactly the splits in $B_\cS(\varnothing\mid X,r')$ with $r':=4r+2$. Since $3r'=12r+6\le n^{19/20}\le n$, Corollary~\ref{cor:small-ball} applies. Using $M(t)\le t^2H(t)\le t^2H(n^{19/20})$ for $t\le 3r'$, together with $\binom{r'}{2}\ge r'^2/4$ and $(u-1)u(u+1)\ge \tfrac34u^3$ for $u\ge2$, the bracket in~\eqref{eq:small-ball} is at most
		\[
		\frac{36\,r'^2}{r'^2}H(n^{19/20}) + \sum_{u=2}^{r'-1}\frac{48\,u^2}{u^3}H(n^{19/20})
		\le \bigl(36+48(1+\log r')\bigr)H(n^{19/20}).
		\]
		Since $H(n^{19/20})\ge1$, the number of small splits is therefore
		\[
		O\bigl(n^2\log n\,H(n^{19/20})\bigr).
		\]
		
		\paragraph{Step 2: Bounding a separated family of balanced splits.}
		Among all splits in $\cS$ of size strictly greater than $4r+2$, choose an inclusion-maximal subfamily $\mathcal{P}$ at pairwise distance strictly greater than $r$. We claim that
		\begin{equation}\label{eq:packing-bound}
			|\mathcal{P}| = O\bigl(\rho^{-2}(\log n)^2\bigr).
		\end{equation}
		Let $C$ be the constant in Theorem~\ref{thm:F_1-bound} (and Lemma~\ref{lem:separated}), fix $A>100(C+1)$, and set
		\[
		K := \bigl\lceil A\rho^{-2}(\log n)^2\bigr\rceil.
		\]
		Since $\rho=\Theta(n^{-1/20})$, we have $K = \Theta\bigl(n^{1/10}(\log n)^2\bigr)$, and hence
		\[
		16\binom{K}{4} = O\bigl(n^{2/5}(\log n)^8\bigr) = o(r).
		\]
		In particular, for all sufficiently large $n$, we have $K\ge 2$, $2K\le n$, $2\le 2\rho^{-1}\log n$, and $16\binom{K}{4}\le r/2 = \rho n/2$. If $|\mathcal{P}|\ge K$, select exactly $K$ splits from $\mathcal{P}$. Every pair of distinct splits in this subfamily has distance at least $r+1>\rho n$, so Lemma~\ref{lem:separated} yields
		\[
		K \le C\bigl(2 + 8\rho^{-1}\log(2K)\bigr)^2
		\le C\bigl(10\rho^{-1}\log n\bigr)^2
		= 100C\rho^{-2}(\log n)^2 < K,
		\]
		a contradiction. Thus $|\mathcal{P}| < K$, establishing~\eqref{eq:packing-bound}.
		
		\paragraph{Step 3: Covering by balls and deducing the recursion.}
		By maximality of $\mathcal{P}$, the radius-$r$ balls centered at the splits in $\mathcal{P}$ cover every split in $\cS$ of size greater than $4r+2$. Each center $s\in\mathcal{P}$ satisfies $\operatorname{size}(s)>4r+2$, and $6r\le n$. By Corollary~\ref{cor:ball-size}, each such ball contains at most
		\[
		2M(6r)
		\le 2(6r)^2 H(6r)
		\le 72r^2 H(n^{19/20})
		\]
		splits. Multiplying by the bound~\eqref{eq:packing-bound} on $|\mathcal{P}|$ and using $\rho^{-2}r^2=n^2$, the total number of splits in $\cS$ of size greater than $4r+2$ is
		\[
		O\bigl(n^2(\log n)^2 H(n^{19/20})\bigr).
		\]
		Adding the small splits from Step~1 and taking the maximum over all $F_2$-free split systems $\cS$ on $n$ elements gives an absolute constant $D_0\ge 1$ and an integer threshold $x_0\ge 2$ such that
		\[
		\frac{M(n)}{n^2} \le D_0(\log n)^2 H(n^{19/20})
		\]
		for all integers $n\ge x_0$.
		
		Now let $x\ge x_0$ be real. For every integer $t$ with $x_0\le t\le x$, monotonicity of $\log$ and $H$ implies
		\[
		\frac{M(t)}{t^2}\le D_0(\log t)^2 H(t^{19/20})\le D_0(\log x)^2 H(x^{19/20}).
		\]
		For the finitely many integers $t$ with $1\le t<x_0$, we have $M(t)/t^2\le H(x_0)$, which is absorbed by setting $D:=\max\bigl(D_0,\; H(x_0)/(\log x_0)^2\bigr)$ since $H(x^{19/20})\ge 1$. Taking the maximum over all integers $1\le t\le x$ establishes~\eqref{eq:quant-recursion}.
		
		\paragraph{Step 4: Iterating the recursion.}
		For $n\ge x_0$, define the decreasing sequence $x_j := n^{(19/20)^j}$ for $j=0,1,\ldots$, and let $J$ be the first index such that $x_J < x_0$. Because $\log x_j = (19/20)^j\log n$ and $x_{J-1}\ge x_0$, we have $(20/19)^{J-1}\le (\log n)/(\log x_0)$, whence $J = O(\log\log n)$. Moreover, $H(x_J)\le H(x_0)=O(1)$. Iterating~\eqref{eq:quant-recursion} $J$ times gives
		\[
		H(n)
		\le H(x_J)\prod_{j=0}^{J-1} D(\log x_j)^2
		\le H(x_0)\bigl(D(\log n)^2\bigr)^J
		= \exp\!\bigl(O((\log\log n)^2)\bigr).
		\]
		Since $M(n)\le n^2 H(n)$, there exists an absolute constant $B>0$ such that $M(n)\le n^2\exp\bigl(B(\log\log n)^2\bigr)$ for all sufficiently large $n$.
	\end{proof}
	
	\section{Concluding remarks}
	
	While Theorem~\ref{thm:main} narrows the upper bound on the maximum size of a 2-weakly compatible split system to $n^2\exp\bigl(B(\log\log n)^2\bigr)$, determining the true quadratic behavior remains open: it is not yet known whether there exists an absolute constant $C_0>0$ such that $M(n)\le C_0 n^2$ for all $n\ge 1$.
	
	The method has two bottlenecks, and improving the bound would require removing both.
	\begin{enumerate}
		\item \emph{The packing bound.} Lemma~\ref{lem:separated} gives $|\mathcal P|=O(\rho^{-2}(\log n)^2)$ for $\rho n$-separated families. It seems plausible that the true packing number is $O(\rho^{-2})$, which would save the factor $(\log n)^2$ in Step~2 of the proof.
		\item \emph{The small-ball estimate.} Even with an optimal packing bound, the recursion would still lose a logarithm, coming from inequality~\eqref{eq:small-ball} in Corollary~\ref{cor:small-ball}. If $M(t)\le ct^2$ for all $t\le 3r$, the sum in~\eqref{eq:small-ball} is of order $\sum_{u\le r} 1/u$, so the bound becomes $\asymp c\,n^2\log r$ rather than $O(cn^2)$. In terms of $H$, the recursion would then read
		\[
		H(n)\le D\log n\; H(n^{19/20}),
		\]
		and iterating it $O(\log\log n)$ times still gives only $H(n)=\exp\bigl(O((\log\log n)^2)\bigr)$, which is the bound of Theorem~\ref{thm:main}.
	\end{enumerate}
	Thus, to reach $M(n)=O(n^2)$ by this approach, one needs both a packing bound $O(\rho^{-2})$ and a version of~\eqref{eq:small-ball} without the $\log r$ factor, so that the recursion has the form $H(n)\le D\,H(n^{19/20})$ with a constant that does not grow with $n$ (or at least a summable loss over scales).
	
	It is also unclear how to turn this ball-covering method into a generic strategy for arbitrary forbidden configurations in set systems or split systems. For instance, for a set system on an $n$-element ground set with VC-dimension at most $k$, the packing number at distance $\rho n$ is $\Theta(\rho^{-k})$, while a Hamming ball can still have size $\Theta(n^k)$ rather than $O(r^k)$ (for example, all subsets of size at most $k$ lie in the ball of radius $k$ around $\varnothing$). Without a localization property such as Lemma~\ref{lem:balls} that confines a ball of radius $r$ to $O(r)$ coordinates, multiplying the packing number by the ball size yields $\Theta(\rho^{-k}n^k)$ and fails to produce a nontrivial bound.
	
	\section*{Acknowledgements}
	
	The author thanks Stefan Gr\"unewald, David Bryant and Paul Tupper for helpful discussions. 
	
	\emph{AI disclosure.} AI assistants were used during the preparation of this manuscript for proposing proof strategies, editing and polishing the exposition, checking arguments and computations (including small-case computer verification of lemmas), and drafting parts of the write-up, including the self-contained proof in Appendix~\ref{app:F1}. The author reviewed all content and takes full responsibility for the results and for any remaining errors.
	
	\appendix
	
	\section{Proof of Theorem~\ref{thm:F_1-bound}}\label{app:F1}
	
	For completeness, we give a self-contained proof of the quadratic bound for $F_1$-free split systems, which appeared in~\cite{Wu2016thesis}. The proof is purely combinatoric. We show that one can take $C=2$. As before, splits on small sets are written by juxtaposition, and juxtaposition of sets denotes their union (e.g.\ $A\mid xBCD$ is $A\mid\{x\}\cup B\cup C\cup D$). We use the notions of restriction and of avoiding a forbidden configuration from Section~\ref{sec:prelim}; note that if $\cS$ avoids $\cF$, then so does every restriction of $\cS$. We also use three further configurations:
	\begin{align*}
		Q_a &= \{1\mid 234,\; 12\mid 34,\; 13\mid 24,\; 14\mid 23\},\\
		Q_b &= \{1\mid 234,\; 2\mid 134,\; 3\mid 124,\; 4\mid 123\},\\
		R &= \{1\mid 23,\; 2\mid 13,\; 3\mid 12\}.
	\end{align*}
	
	\subsection*{A.1 The derivative $\partial_x$}
	
	For a split system $\cS$ on $X$ and $x\in X$, let
	\[
	\partial_x\cS := \bigl\{A\mid B \text{ split of } X\setminus\{x\} : \; Ax\mid B\in\cS \text{ and } A\mid Bx\in\cS\bigr\}.
	\]
	
	\begin{lemma}\label{lem:deriv-count}
		$|\cS| = |\cS|_{X\setminus\{x\}}| + |\partial_x\cS|$.
	\end{lemma}
	
	\begin{proof}
		The map $\cS\to\cS|_{X\setminus\{x\}}$ is surjective, and a split $A\mid B$ of $X\setminus\{x\}$ has exactly the two possible preimages $Ax\mid B$ and $A\mid Bx$. It therefore has two preimages in $\cS$ exactly when $A\mid B\in\partial_x\cS$, and one otherwise.
	\end{proof}
	
	\begin{theorem}\label{thm:deriv}
		Let $\cF$ be a split system on a $k$-element set $K$, let $e\in K$, and let $\cF|_{K\setminus\{e\}}$ be its restriction. If a split system $\cS$ on $X$ avoids $\cF$, then $\partial_x\cS$ avoids $\cF|_{K\setminus\{e\}}$ for every $x\in X$.
	\end{theorem}
	
	\begin{proof}
		Suppose $\partial_x\cS$ contains $\cF|_{K\setminus\{e\}}$ with respect to an injection $\varphi:K\setminus\{e\}\to X\setminus\{x\}$. That is, for each $g\in\cF|_{K\setminus\{e\}}$ there is a split $s_g\in\partial_x\cS$ whose restriction to $\varphi(K\setminus\{e\})$ is $\varphi(g)$. Extend $\varphi$ to $K$ by $\varphi(e)=x$. For each $f\in\cF$, let $g=f|_{K\setminus\{e\}}$, and let $\tilde s_f$ be the lift of $s_g$ to $X$ that puts $x$ on the side corresponding to the side of $e$ in $f$. Both lifts of $s_g$ belong to $\cS$ by the definition of $\partial_x\cS$, so $\tilde s_f\in\cS$, and the restriction of $\tilde s_f$ to $\varphi(K)$ is $\varphi(f)$. Hence $\cS$ contains $\cF$, a contradiction.
	\end{proof}
	
	We use two special cases of Theorem~\ref{thm:deriv}.
	
	\begin{corollary}\label{cor:deriv}
		\begin{enumerate}[label=(\alph*)]
			\item If $\cS$ avoids $F_1$, then $\partial_x\cS$ avoids $Q_a$ and $Q_b$ for every $x$.
			\item If $\cT$ avoids $Q_a$, then $\partial_y\cT$ avoids $R$ for every $y$.
		\end{enumerate}
	\end{corollary}

	\subsection*{A.2 $R$-free systems are linear}
	
	\begin{lemma}\label{lem:linear}
		Let $\cU$ be a split system on a set $Z$ that avoids $R$ and has at least $4$ splits (the empty split counts). Then there is an ordering $z_1,\dots,z_k$ of $Z$ such that every split of $\cU$ is of the form $\{z_1,\dots,z_i\}\mid\{z_{i+1},\dots,z_k\}$ for some $0\le i\le k$.
	\end{lemma}
	
	\begin{proof}
		\emph{Step 1: $\cU$ is compatible} (that is, for any two splits $A_1\mid B_1$, $A_2\mid B_2$ in $\cU$, one of $A_1\cap A_2$, $A_1\cap B_2$, $B_1\cap A_2$, $B_1\cap B_2$ is empty). Suppose $s_1=A_1\mid B_1$ and $s_2=A_2\mid B_2$ are not, so the four cells $V_1=A_1\cap A_2$, $V_2=A_1\cap B_2$, $V_3=B_1\cap A_2$, $V_4=B_1\cap B_2$ are nonempty. Let $s_3\in\cU\setminus\{s_1,s_2\}$ and let $c:Z\to\{0,1\}$ be a $2$-coloring defining $s_3$. For $v_i\in V_i$ ($i=1,2,3,4$), the splits $s_1,s_2$ restrict on $\{v_1,v_2,v_3\}$ to $v_3\mid v_1v_2$ and $v_2\mid v_1v_3$, so $s_3$ does not restrict to $v_1\mid v_2v_3$ there, as $\cU$ avoids $R$. In the same way, from the triples $\{v_1,v_2,v_4\}$, $\{v_1,v_3,v_4\}$, $\{v_2,v_3,v_4\}$, the split $s_3$ does not restrict to $v_2\mid v_1v_4$, $v_3\mid v_1v_4$, $v_4\mid v_2v_3$ respectively. This leaves only three possibilities for $c$ on $\{v_1,v_2,v_3,v_4\}$: constant, $v_1v_2\mid v_3v_4$, or $v_1v_3\mid v_2v_4$. (If $c(v_1)=c(v_4)$, then $c(v_2)=c(v_3)=c(v_1)$ is forced. If $c(v_1)\ne c(v_4)$, then $c(v_2)=c(v_3)$ would isolate $v_1$ or $v_4$, so $c(v_2)\neq c(v_3)$.) In each of these, the colors of any three of the four elements determine the color of the fourth. Consequently $c$ is constant on each of $V_1,V_2,V_3,V_4$: if two elements of one cell had different colors, then, fixing representatives of the other three cells, they would both be forced to the same color. Hence $c$ is given by four colors $(c_1,c_2,c_3,c_4)$ forming one of the three patterns above, i.e.\ $s_3$ is $\varnothing\mid Z$, $s_1$, or $s_2$. Thus a system with an incompatible pair has at most $3$ splits, contradicting $|\cU|\ge 4$.
		
		\emph{Step 2: compatible and $R$-free implies linear.} Fix $z_0\in Z$ and orient every nonempty split of $\cU$ as $A\mid A^c$ with $z_0\notin A$; let $\mathcal A$ be the family of these sets $A$. Since $z_0\in A^c\cap A'^c$, compatibility means that any two members of $\mathcal A$ are nested or disjoint. If $A_1,A_2\in\mathcal A$ are disjoint and both contained in some $M\in\mathcal A$, take $a_i\in A_i$: the splits corresponding to $A_1$, $A_2$, $M$ restrict on $\{a_1,a_2,z_0\}$ to $a_1\mid a_2z_0$, $a_2\mid a_1z_0$, $z_0\mid a_1a_2$, which is $R$. Hence below every member of $\mathcal A$ the members form a chain. Likewise $\mathcal A$ has at most two maximal members: three pairwise disjoint maximal members $M_1,M_2,M_3$ with $a_i\in M_i$ give $a_i\mid\text{rest}$, $i=1,2,3$, which is $R$. So $\mathcal A$ is the union of one or two chains $\mathcal C_1,\mathcal C_2$ (possibly empty), whose maximal members $M_1,M_2$ are disjoint. Order $Z$ as follows: first the members of $\mathcal C_1$ from the smallest to the largest (each new block being the new elements), then $Z\setminus(M_1\cup M_2)$ (which contains $z_0$), then the blocks of $\mathcal C_2$ from the largest to the smallest. Every member of $\mathcal C_1$ is then an initial segment, every member of $\mathcal C_2$ is a final segment, and the empty split is the initial segment of length $0$.
	\end{proof}
	
	\subsection*{A.3 A cheap element}
	
	\begin{proposition}\label{prop:cheap}
		Let $\cT$ be a split system on a set $Y$ with $|Y|\ge 4$ that avoids $Q_a$ and $Q_b$. Then there is $y\in Y$ with $|\partial_y\cT|\le 3$.
	\end{proposition}
	
	\begin{proof}
		If $y\mid Y\setminus\{y\}\in\cT$ for four distinct elements $y$, these four splits form $Q_b$. So there is $x\in Y$ with $x\mid Y\setminus\{x\}\notin\cT$. Put $Z=Y\setminus\{x\}$ and $\cU=\partial_x\cT$. Then $\varnothing\mid Z\notin\cU$ (it would force $x\mid Z\in\cT$), and $\cU$ avoids $R$ by Corollary~\ref{cor:deriv}(b). If $|\cU|\le 3$ we take $y=x$. Otherwise Lemma~\ref{lem:linear} applies, so every split of $\cU$ is $P_i\mid Z\setminus P_i$ for an initial segment $P_i\neq\varnothing,Z$ of one ordering of $Z$. Choose three of them $P_{1}\subsetneq P_2\subsetneq P_3$ and put
		\[
		A=P_1,\quad B=P_2\setminus P_1,\quad C=P_3\setminus P_2,\quad D=Z\setminus P_3,
		\]
		all nonempty. Since the three splits lie in $\partial_x\cT$, both of their lifts lie in $\cT$:
		\[
		s_1=A\mid xBCD,\ \ s_2=xA\mid BCD,\ \ s_3=AB\mid xCD,\ \ s_4=xAB\mid CD,\ \ s_5=ABC\mid xD,\ \ s_6=xABC\mid D.
		\]
		Fix $x'\in B$. We claim that $|\partial_{x'}\cT|\le 2$.
		
		Let $A'\mid B'$ be a split in $\partial_{x'}\cT$, oriented so that $x\in B'$. Thus $A'\subseteq Y\setminus\{x,x'\}$, and
		\[
		s'_1=A'x'\mid B',\qquad s'_2=A'\mid B'x'
		\]
		both lie in $\cT$. Note that $A'\setminus B=A'\cap(A\cup C\cup D)$. In each case below, we list four splits of $\cT$ that restrict, on the stated four elements, to a copy of $Q_a$ or $Q_b$.
		
		\begin{enumerate}[label=(\arabic*)]
			\item \emph{$A'$ meets $A\cup C\cup D$.} Otherwise take $a\in A$, $c\in C$: on $\{a,x,x',c\}$ the splits $s_1,s_5,s'_1,s_4$ restrict to $a\mid xx'c$, $x\mid ax'c$, $x'\mid axc$, $c\mid axx'$, which is $Q_b$.
			\item \emph{$A'$ does not meet both $A$ and $C\cup D$.} Otherwise take $a\in A'\cap A$, $c\in A'\cap(C\cup D)$: on $\{x,a,c,x'\}$ the splits $s'_1,s_2,s_3,s'_2$ restrict to $x\mid acx'$, $xa\mid cx'$, $xc\mid ax'$, $xx'\mid ac$, which is $Q_a$ with $1=x$.
			\item \emph{If $A'$ meets $A$, then $A\subseteq A'$.} Otherwise take $a'\in A\setminus A'$ and $c\in C$ (note $c\notin A'$ by~(2)): on $\{a',c,x,x'\}$ the splits $s_1,s_4,s_5,s'_1$ restrict to $a'\mid cxx'$, $c\mid a'xx'$, $x\mid a'cx'$, $x'\mid a'cx$, which is $Q_b$.
			\item \emph{If $A'$ meets $C\cup D$, then $A'$ meets $D$.} Otherwise take $c\in A'\cap C$, $d\in D$: on $\{x,x',c,d\}$ the splits $s_2,s_3,s_6,s'_2$ restrict to $x\mid x'cd$, $x'\mid xcd$, $d\mid xx'c$, $c\mid xx'd$, which is $Q_b$.
			\item \emph{If $A'$ meets $D$, then $C\subseteq A'$.} Otherwise take $d\in A'\cap D$, $c\in C\setminus A'$: on $\{x',x,d,c\}$ the splits $s_3,s_4,s'_1,s_5$ restrict to $x'\mid xdc$, $x'x\mid dc$, $x'd\mid xc$, $x'c\mid xd$, which is $Q_a$ with $1=x'$.
			\item \emph{If $A'$ meets $D$, then $D\subseteq A'$.} Otherwise take $d\in D\setminus A'$ and $c\in C\subseteq A'$ (by~(5)): the splits $s_2,s_3,s_6,s'_2$ restrict on $\{x,x',c,d\}$ to the same four splits as in~(4), which is $Q_b$.
		\end{enumerate}
		If $A'$ meets $A$ then, by (2) and (3), $A'\setminus B=A$. If $A'$ meets $C\cup D$, then by (2), (4), (5), (6), $A'\setminus B=C\cup D$. By~(1) one of the two happens. Hence $A'\setminus B\in\{A,\,C\cup D\}$.
		
		It remains to show that at most one $A'$ occurs for each value of $A'\setminus B$. Let $A_1'\mid B_1'$ and $A_2'\mid B_2'$ be two distinct splits in $\partial_{x'}\cT$ (oriented with $x\in B_1'\cap B_2'$) such that $A_1'\setminus B=A_2'\setminus B=:E\in\{A,C\cup D\}$. Then $A_1'$ and $A_2'$ differ in an element $b'\in B\setminus\{x'\}$, say $b'\in A_1'\setminus A_2'$. Take $e\in E$. On $\{e,b',x,x'\}$ the following four splits of $\cT$ restrict to a copy of $Q_a$ with $1=e$: for $E=A$, they are $s_1,s_2$, and the splits $A_1'\mid B_1'x'$ and $A_2'x'\mid B_2'$, giving
		\[
		e\mid b'xx',\quad ex\mid b'x',\quad eb'\mid xx',\quad ex'\mid b'x;
		\]
		for $E=C\cup D$ the first two are replaced by $s_4$ and $s_3$ (restricting to $e\mid b'xx'$ and $ex\mid b'x'$), and the last two are the same. This contradicts that $\cT$ avoids $Q_a$. Therefore $|\partial_{x'}\cT|\le 2$.
	\end{proof}
	
	\subsection*{A.4 Conclusion}
	
	\begin{lemma}\label{lem:linear-bound}
		Let $f(m)$ be the maximum size of a split system on an $m$-element set that avoids $Q_a$ and $Q_b$. Then $f(m)\le 3m-5$ for all $m\ge 3$.
	\end{lemma}
	
	\begin{proof}
		For $m=3$ there are only $4$ splits, so $f(3)\le 4=3\cdot 3-5$. For $m\ge 4$ and such a system $\cT$, Proposition~\ref{prop:cheap} gives $y$ with $|\partial_y\cT|\le 3$; since $\cT|_{Y\setminus\{y\}}$ also avoids $Q_a,Q_b$, Lemma~\ref{lem:deriv-count} gives $f(m)\le f(m-1)+3$.
	\end{proof}
	
	\begin{proof}[Proof of Theorem~\ref{thm:F_1-bound}]
		Let $\cS$ be $F_1$-free on $X$ with $|X|=n\ge 4$ and pick any $x\in X$. By Corollary~\ref{cor:deriv}(a), $\partial_x\cS$ avoids $Q_a,Q_b$, so $|\partial_x\cS|\le f(n-1)\le 3n-8$ by Lemma~\ref{lem:linear-bound}. Since $\cS|_{X\setminus\{x\}}$ is $F_1$-free, Lemma~\ref{lem:deriv-count} gives $M_1(n)\le M_1(n-1)+3n-8$. With $M_1(3)\le 4$ we get
		\[
		M_1(n)\le 4+\sum_{k=4}^{n}(3k-8)=\tfrac32n^2-\tfrac{13}{2}n+10\le \tfrac32 n^2<2(n+1)^2 \qquad (n\ge 4).
		\]
		For $n\le 3$, $M_1(n)\le 2^{n-1}\le n^2<2(n+1)^2$ trivially. So the theorem holds with $C=2$.
	\end{proof}

\end{document}